\documentclass{amsart}

\usepackage{amscd,esint}
\usepackage{mathtools}
\usepackage{bm}
\usepackage{amsfonts}
\usepackage{graphicx}
\usepackage{xcolor}
\usepackage{mathrsfs}
\usepackage{stmaryrd}
\usepackage{epsfig,color}
\usepackage{blindtext}
\usepackage{enumerate}
\usepackage{enumitem}
\usepackage{geometry}
\usepackage{color}
\usepackage[lite, alphabetic]{amsrefs}

\usepackage[colorlinks,linktocpage]{hyperref}
\hypersetup{linkcolor=[rgb]{0,0,0.715}}
\hypersetup{citecolor=[rgb]{0,0.715,0}}

\newtheorem{thm}{Theorem}[section]

\newtheorem{prop}[thm]{Proposition}
\newtheorem{lem}[thm]{Lemma}

\theoremstyle{definition}

\usepackage{comment}

\theoremstyle{remark}
\newtheorem{rem}[thm]{Remark}

\newcommand{\R}{\mathbb{R}}

\renewcommand{\subset}{\subseteq}

\newcommand{\vol}{\mathrm{vol}}

\newcommand{\im}{\mathrm{im}}
\newcommand{\Ann}{\mathrm{Ann}}
\newcommand{\dR}{\mathrm{dR}}
\newcommand{\Ric}{\mathrm{Ric}}
\newcommand{\Htwo}{\mathcal{H}_2^1}

\makeatletter
\let\c@equation\c@thm
\makeatother
\numberwithin{equation}{section}

\title[First Betti number bounds]{First Betti number bounds under nonnegative Ricci curvature outside a compact set}

\author{Jiayin Pan}
\address[Jiayin Pan]{Department of Mathematics, University of California, Santa Cruz, CA, USA.}
\email{jpan53@ucsc.edu}

\author{Zhu Ye}
\address[Zhu Ye]{Department of Mathematical Sciences, Tsinghua University, Beijing 100084,
People’s Republic of China}
\email{yezhu@tsinghua.edu.cn}

\begin{document}

\begin{abstract}
Let $(M,g)$ be a complete Riemannian $n$-manifold. Suppose that for some
point $p\in M$, radius $R>0$, and number $\kappa>0$, $M$ satisfies
$\Ric\geq-(n-1)\kappa$ on the ball $B_R(p)$ and $\Ric\geq0$ on its
complement. We prove that the first Betti number 
$b_1(M)$ is bounded above by some constant $C(n,\kappa R^2)$.
\end{abstract}
\maketitle

\parskip=4pt plus 0.5pt

\section{Introduction}
In 1946, Bochner proved that every harmonic one-form on a closed
Riemannian manifold $M^n$ with nonnegative Ricci curvature is
parallel \cite{Boc46}. Since a parallel one-form is determined by its value at
a single point, Hodge theory gives a bound on the first Betti number $b_1(M)\leq n$. Equality
holds precisely when $M$ is isometric to a flat torus. Since then, the relation between Ricci
curvature and the first Betti number has been studied extensively.

For closed manifolds, 
Gromov \cite{Gro81} and Gallot \cite{Gal83} showed that there is
an $\varepsilon(n)>0$ such that a closed Riemannian $n$-manifold
with diameter one and $\Ric\geq-\varepsilon(n)$ satisfies
$b_1(M)\leq n$.  By the work of
Colding \cite{Col97} and Cheeger--Colding
\cite[Theorem A.1.13]{CC97}, if $\varepsilon(n)$ is sufficiently
small and $b_1(M)=n$, then $M$ is diffeomorphic to the torus
$\mathbb T^n$.

For open $n$-manifolds with nonnegative Ricci curvature,
Anderson obtained an upper bound for the first Betti number in
terms of volume growth. His packing argument with translates of
a fundamental domain shows that if
$\operatorname{vol}(B_R(p))\geq cR^k$ for some $p\in M$, some
$c>0$, and all sufficiently large $R$, then
$b_1(M)\leq n-k$ \cite{And90}.
Since every such manifold has at least linear volume growth
\cite{Yau76}, it follows that $b_1(M)\leq n-1$
(cf.~\cite[Theorem~4]{CG71} for the earlier group growth estimate).
The second author proved that equality holds precisely when $M$ is flat and has
an $(n-1)$-dimensional torus as a soul \cite{Ye24}. Recently, a splitting result for the universal cover when $b_1(M)=n-2$ was proved by Cucinotta--Magnabosco--Semola \cite{CMS26}.

In this paper, we allow the Ricci curvature to be negative on a fixed ball. Our main theorem bounds the first Betti number in terms of the dimension and the Ricci lower bound on that ball, after normalizing its radius to one.

\begin{thm}\label{thm:main}
   Given $n\ge 2$ and $\kappa>0$, there is a constant $C(n,\kappa)$ such that for any complete $n$-manifold $M$ with 
   \begin{equation}\label{eq:cond}
  \Ric\ge -(n-1)\kappa \text{ on } B_1(p),\quad \Ric\ge 0 \text{ on } M \setminus B_1(p)
  \end{equation}
  for some $p\in M$, its first Betti number satisfies $b_1(M)\le C(n,\kappa)$.
\end{thm}

The problem of whether $b_1(M)$ is finite in the setting of Theorem \ref{thm:main} was first raised by Jiaping Wang \cite[page 685]{Wan95} and has been open since then. There are quite a few research for complete manifolds with nonnegative Ricci curvature outside a compact set, assuming the finiteness of $b_1$. Li-Tam showed that a sufficiently distant annulus meets each unbounded component outside its inner ball in a connected set. From this they obtained volume comparison on the ends, estimates for Green's functions, and dimension formulas for spaces of harmonic functions \cite[Section 6]{LT95}.
Wang used finite $b_1$ to bound the dimension of the space of harmonic functions of at most linear growth
\cite[Theorem~1.1]{Wan95}. Tam showed how Li and Tam's volume comparison gives a dimension
bound for harmonic functions of polynomial growth when $b_1$ is finite \cite[Theorem 1.4 and Remark 1.6(3)]{Tam98}. See also 
Holopainen \cite[\S3, example(4)]{Hol99}, Lee \cite[Corollary 1.3]{Lee01}, Lee \cite[Theorems 3.3 and 4.4]{Lee04}, Grigor'yan and Saloff-Coste \cite[Theorem 1.1 and Proposition 7.8]{GSC05}, 
 Chen-Sung \cite[Remark 1.2 and Corollary 1.3]{CS07}.

To prove Theorem \ref{thm:main}, we distinguish two contributions
to the first Betti number. Let $V_\infty\subset H_1(M)$
consist of the classes that, for every compact set $K\subset M$,
admit a cycle representative in $M\setminus K$. 
The quotient space $H_1(M;\mathbb R)/V_\infty$ is naturally isomorphic to the dual of $I_c$, the subspace of classes represented by compactly supported smooth closed one-forms, provided $I_c$ is finite-dimensional; see Proposition \ref{prop:isom_Ic_star}. Therefore, it suffices to bound $\dim I_c$ and $\dim V_\infty$.

Since every class in $I_c$ has an $L^2$ harmonic representative, to bound $\dim I_c$, it suffices to bound the dimension of $\Htwo(M)$, the space of $L^2$ harmonic $1$-forms; see Lemma \ref{lem:reduce_to_harmonic}. For any $L^2$ harmonic $1$-form $\omega$ on $M$, we use a quantitative version of Bochner's argument by cutoff functions to bound the $L^2$ of its covariant derivative by its $L^2$ integrand on
$B_1(p)$; see Proposition \ref{prop:energy}. Then we prove a uniform pointwise bound $|\omega(x)|$ for all $x\in B_1(p)$; see Proposition \ref{prop:pointwise_estimate}. This pointwise estimate enables us to employ a method of Peter Li \cites{Li80,Li97} to estimate the dimension of $\Htwo(M)$.

To bound $\dim V_\infty$, we represent any finite collection of classes in $V_\infty$ by cycles in a common remote annulus
$B_{2R}(p)\setminus\overline{B_R(p)}$. We use a result of Kapovitch--Wilking on the number of generators of local fundamental groups \cite{KW11} and Liu's ball covering theorem \cite{Liu93} to bound the first homology image of such an annulus uniformly; see Proposition \ref{prop:annulus_bound}. This gives a desired bound on $\dim V_\infty$. 

\textit{AI use declaration.} Most proofs and mathematical ideas in this paper were found by ChatGPT; a notable exception is the idea to use Kapovitch--Wilking's result \cite{KW11} and Liu's ball covering theorem \cite{Liu93} to control the first homology image of remote balls and remote annuli. The role of the authors has been mostly to understand the proofs and improve the exposition.

\textit{Acknowledgments.} J. Pan is partially supported by Simons Foundation Travel Support for Mathematicians.

\section{The topological reduction}

On a smooth manifold $M$, we write $C^\infty(M)$ for the space of smooth functions on $M$, $\Omega^1(M)$ for the space of smooth $1$-forms on $M$, and $\Omega_c^{\infty}(M)$ for the space of compactly supported smooth 1-forms on $M$. We denote $H^1_{\dR}(M)$ the first de Rham cohomology
$$H^1_{\dR}(M):=\dfrac{\{\omega \in \Omega^1(M)\mid d\omega=0\}}{dC^\infty(M)}.$$

To estimate $b_1(M)=\dim H_1(M;\R)$ under the setting of Theorem \ref{thm:main}, we consider two spaces below.

We set 
\begin{equation} \label{eq:Ic_def}
I_c:=\dfrac{\{\omega \in \Omega_c^1(M)\mid d\omega=0\}}{dC^\infty(M)\cap\Omega_c^1(M)},  
\end{equation}
which is naturally identified with the subspace of $H^1_{\dR}(M)$
consisting of cohomology classes admitting compactly
supported smooth representatives. We recall the de Rham isomorphism
$$H^1_{\dR}(M)\cong H_1(M;\R)^*$$
given by integration; more specifically, every class $[\omega]\in H^1_{\dR}(M)$, where $\omega$ is a smooth closed $1$-form, corresponds to the linear function
$$\mathcal{I}^{[\omega]}:H_1(M;\R) \to \R,\quad [\sigma]\mapsto \int_{\sigma} \omega.$$
With this isomorphism, we can view $I_c\subseteq H_1(M;\R)^*$.

 We also define the homology at infinity:
\begin{equation}\label{eq:V_infty_def}
V_r:=\im(H_1(M-\overline{B_r}(p);\R)\to H_1(M;\R)),\quad V_\infty := \bigcap_{j=1}^\infty V_j.
\end{equation}

For each $V_j$, as a subspace in $H_1(M;\R)$, we denote
$\Ann(V_j)$ the set of elements in $H_1(M;\R)^*\cong H^1_{\dR}(M)$ that vanish on $V_j$. 

   \begin{lem}\label{lem:Ic_Ann}
      Under the notations \eqref{eq:V_infty_def} and \eqref{eq:Ic_def}, 
      $$I_c=\bigcup_{j=1}^\infty \Ann(V_j).$$
      Consequently, if $I_c$ is finite dimensional, then $I_c= \Ann(V_j)$ for all $j$ sufficiently large.
   \end{lem}

   \begin{proof}
       Let $[\omega]\in I_c$, where $\omega$ is a compactly supported closed $1$-form. Then the integration of $\omega$ vanishes on any loop in $M-\overline{B_j}(p)$ for all $j$ large. Hence $[\omega]\in \Ann(V_j)$ for all $j$ large.

       Conversely, if $\omega$ is a closed $1$-form on $M$ such that the class $[\omega]\in \Ann(V_j)$ for some $j$, then the integration of $\omega$ on any loop in $M-\overline{B_j}(p)$ vanishes. Hence there is a smooth function $f\in C^\infty(M-\overline{B_j})$ such that $df=\omega$ on $M-\overline{B_j}$. Let $\psi$ be a smooth bump function that is supported in $M-\overline{B_j}(p)$ and takes value $1$ outside $B_{2j}(p)$. We extend $\psi f\in C^\infty(M-\overline{B_j})$ to a smooth function on $M$ by zero. Then $\omega-d(\psi f)$ is a compactly supported and closed $1$-form that represents $[\omega]$. This shows $[\omega]\in I_c$.

       Lastly, we assume that $I_c$ is finite dimensional. When $j'>j$, we have $V_{j'}\subseteq V_j$ and thus $\Ann(V_{j'})\supseteq \Ann(V_j)$. Hence $I_c=\Ann(V_j)$ whenever $j$ is sufficiently large.
   \end{proof}

  \begin{prop}\label{prop:isom_Ic_star}
       If $I_c$ is finite dimensional, then there is a canonical isomorphism
       $$\mathcal{I}: H_1(M;\R)/V_\infty \to I_c^*$$
       induced by the integration $(\mathcal{I}_{[\sigma]})[\omega]=\int_{\sigma} \omega$, where $[\sigma]\in H_1(M,\R)$ and $[\omega]\in I_c$.
   \end{prop}

   \begin{proof}
       We shall show that the map
       $\mathcal{I}: H_1(M;\R) \to I_c^*$ defined by $\mathcal{I}([\sigma]):=\mathcal{I}_{[\sigma]}\in I_c^*$ has kernel $V_\infty$ and is surjective. By Lemma \ref{lem:Ic_Ann}, $I_c=\Ann(V_j)$, where $j\ge j_0$ is large. In the following, we fix such a large $j$.

       $V_\infty\subseteq \ker \mathcal{I}$: Let $[\sigma]\in V_\infty$, then $[\sigma]\in V_i$ for all $i$.  For any $[\omega]\in I_c=\Ann(V_j)$, we have  $(\mathcal{I}_{[\sigma]})[\omega]=0$. This shows $[\sigma]\in\ker \mathcal{I}$.
       
       $\ker \mathcal{I} \subseteq V_\infty$: Let $[\sigma]\in V-V_\infty$. By Lemma \ref{lem:Ic_Ann}, we can choose a large $k$ such that $$[\sigma]\not\in V_k,\quad \Ann(V_k)=I_c.$$
       Then there is some $[\omega]\in H_1(M;\R)^*$ such that $[\omega]$ vanishes on $V_k$ but $\int_\sigma \omega \not=0$. Hence $[\omega]\in I_c$ and  $[\sigma]\not \in \ker\mathcal{I}$. This shows $\ker \mathcal{I} \subseteq V_\infty$.

       Lastly, we show that $\mathcal{I}$ is surjective. Suppose that $\im \mathcal{I}$ is a proper subspace of $I_c^*$. Then there is some $[\omega]\in I_c^{**}\cong I_c$ such that $[\omega]\not= 0$ and $[\omega]$ vanishes on $\im\mathcal{I}$, i.e.,
       $(\mathcal{I}[\sigma])[\omega]=0$ for all $[\sigma]\in H_1(M;\R)$. By de Rham isomorphism, we conclude that $[\omega]=0$; a contradiction. We complete the proof of surjectivity.
   \end{proof}

   To estimate $\dim I_c$, we use the $L^2$ harmonic $1$-forms. The reference is the notes by Carren \cite[Section 1]{Car07}. We denote by $\mathcal{H}^1_2(M)$ the set of harmonic $L^2$ $1$-forms on $M$
   $$\mathcal{H}^1_2(M):=\{ \omega\in L^2(T^* M) \mid \Delta \omega=0 \text{ in distribution} \},$$
   where $\Delta=dd^*+d^* d $ is the Hodge Laplacian. By standard elliptic regularity, forms in $\mathcal{H}^1_2(M)$ are smooth.

\begin{lem}
\label{lem:reduce_to_harmonic}
On a complete Riemannian manifold, every compactly supported smooth
closed 1-form $\alpha$ has a decomposition
\begin{equation}\label{eq:decomposition}
 \alpha=df+h,
 \qquad f\in C^\infty(M),\quad
 h\in\Omega^1(M)\cap L^2(T^*M),\quad \Delta h=0.
\end{equation}
In particular, $\dim I_c\leq\dim\Htwo(M)$.
\end{lem}

\begin{proof}
The $L^2$ Hodge decomposition
\cite[(1.3)]{Car07}, restricted to closed forms, gives
$$\alpha=\theta+h,
 \quad \theta\in\overline{dC_c^\infty(M)},
 \quad h\in\Omega^1(M)\cap L^2(T^*M),
 \quad \Delta h=0,$$
where the closure is taken in $L^2$ topology. Since $\theta=\alpha-h$
is smooth, the exactness lemma \cite[Lemma 1.11, pp. 8--9]{Car07}
gives $\theta=df$ for some smooth function $f$.

Choose a basis $\{[\alpha_i]\}_{i\in I}$ of $I_c$ with compactly
supported smooth closed representatives, and write $\alpha_i=df_i+h_i$ as above. Then $[h_i]=[\alpha_i]$. It is clear that the
$h_i$ are linearly independent in $\Htwo(M)$, thus proving the inequality; in fact, if $\sum_i c_ih_i=0$, then $\sum_i c_i\alpha_i$ is exact and $\sum_i c_i[\alpha_i]=0$.
\end{proof}

Thanks to Proposition \ref{prop:isom_Ic_star} and Theorem \ref{lem:reduce_to_harmonic}, the proof of Theorem \ref{thm:main} is reduced to the following two bounds. Their proofs are given in Section 3 and Section 4, respectively.

\begin{prop}
\label{prop:harmonic_bound}
Under \eqref{eq:cond}, there is a constant $C_2(n,\kappa)<\infty$ such that
$$\dim \mathcal{H}^1_2(M)\leq C_2(n,\kappa).$$
\end{prop}

\begin{prop}
\label{prop:infty_bound}
Under \eqref{eq:cond}, there is a constant $C_\infty(n,\kappa)<\infty$ such that
$$\dim V_\infty \leq C_\infty(n,\kappa).$$
\end{prop}

\begin{proof}[Proof of Theorem~\ref{thm:main}]
By Proposition \ref{prop:harmonic_bound} and Lemma \ref{lem:reduce_to_harmonic}, $I_c$ is finite-dimensional. It follows from Proposition \ref{prop:isom_Ic_star} that $\dim(V/ V_\infty)=\dim I_c$. The two estimates and Lemma \ref{lem:reduce_to_harmonic} now give
\begin{equation*}
 b_1(M)=\dim V_\infty +\dim I_c \le \dim V_\infty +\dim \mathcal{H}^1_2(M) \le C_\infty(n,\kappa)+C_2(n,\kappa).
\end{equation*}
\end{proof}

\section{Bounding the dimension of the space of $L^2$ harmonic $1$-forms}

In this section, we prove Proposition \ref{prop:harmonic_bound}. Our approach can be viewed as a quantitative version of Bochner's argument for closed $n$-manifolds with $\Ric\geq 0$. For a harmonic 1-form $\omega$, the Bochner
formula gives 
\begin{equation} \label{eq:Bochner}
\frac12\Delta|\omega|^2
 =|\nabla\omega|^2
  +\operatorname{Ric}(\omega^\sharp,\omega^\sharp),
\end{equation}
where $\Delta=\mathrm{div}\nabla$ and $\omega^{\sharp}$ is given by $g(\omega^\sharp,X)=\omega(X)$ for every vector field $X$. On a closed manifold $M$ with
$\Ric\ge0$, Hodge theory identifies $H^1(M;\R)$ with the space of harmonic 1-forms. One immediately obtains from \eqref{eq:Bochner} that $\nabla \omega\equiv 0$. Since a parallel 1-form is uniquely determined by its value at any fixed point, we result in $b_1(M)\le n$.

In our setting, the Ricci curvature can
be negative only inside $B_1(p)$. Integrating \eqref{eq:Bochner} with compactly
supported cutoffs and using $\omega\in L^2(T^* M)$ to let the cutoff
radius tend to infinity give:

\begin{prop}\label{prop:energy}
Let $M$ be a complete manifold with \eqref{eq:cond}.
Then every $\omega\in \Htwo (M)$ satisfies
\begin{equation} \label{eq:energy1}
\int_M|\nabla\omega|^2
 \le (n-1)\kappa \int_{B_1(p)}|\omega|^2.
\end{equation}
\end{prop}

\begin{proof}
For each $s>1$, let $\chi_s$ be a compactly supported smooth function such that
   \begin{equation}\label{eq:cutoff_chi}
   \chi_s\equiv 1 \text{ on } B_s(p),\quad \mathrm{supp}(\chi_s)\subseteq B_{2s}(p), \quad |\nabla \chi_s|\le 10s^{-1}.
   \end{equation}
   Multiplying the Bochner formula \eqref{eq:Bochner} by $\chi_s^2$ and integrating by parts, we obtain
   \begin{equation}\label{eq:bochner_ibp}
   \int_M \chi_s^2|\nabla\omega|^2 + \int_M \Ric(\chi_s \omega^\#,\chi_s \omega^\#)=\dfrac{1}{2}\int_M \chi_s^2 \Delta |\omega|^2=-\int_M \chi_s\langle  \nabla \chi_s,\nabla |\omega|^2 \rangle.
   \end{equation}
   Let $\{e_i\}$ be a local orthonormal frame. We compute
   \begin{align*}
      |\nabla(\chi_s \omega)|^2&=\sum_{i=1}^n |\nabla_{e_i}(\chi_s\omega)|^2=\sum_{i=1}^n |e_i(\chi_s) \omega + \chi_s\nabla_{e_i}\omega|^2\\
      &=\sum_{i=1}^n e_i(\chi_s)^2|\omega|^2 +\sum_{i=1}^n \chi_s^2 |\nabla_{e_i}\omega|^2 +2\sum_{i=1}^n \chi_s \langle e_i(\chi_s)\omega,\nabla_{e_i}\omega \rangle\\
      &= |d\chi_s|^2|\omega|^2 +\chi_s^2 |\nabla \omega|^2 + \chi_s \sum_{i=1}^n e_i(\chi_s)\cdot d|\omega|^2(e_i)\\
      &=|d\chi_s|^2|\omega|^2 +\chi_s^2 |\nabla \omega|^2 + \chi_s \langle d\chi_s,d|\omega|^2 \rangle.
   \end{align*}
   Integrating both sides and combining with \eqref{eq:bochner_ibp}, we obtain 
   $$\int_M|\nabla(\chi_s\omega)|^2 + \int_M \Ric(\chi_s \omega^\#,\chi_s \omega^\#) = \int_M |d\chi_s|^2|\omega|^2.$$
   Using \eqref{eq:cutoff_chi}, $\Ric\ge-(n-1)\kappa$ on $B_1(p)$, and $\Ric\ge 0$ outside $B_1(p)$ give
   $$\int_{B_s(p)} |\nabla \omega|^2 \le (n-1)\kappa \int_{B_1(p)} |\omega|^2 + 100s^{-2}\int_M |\omega|^2.$$
   Letting $s\to\infty$, since $\omega$ is $L^2$, we obtain
   $$\int_M |\nabla \omega|^2 \le (n-1)\kappa \int_{B_1(p)} |\omega|^2.$$
\end{proof}

\begin{rem}
   When $M$ has $\Ric\ge 0$ everywhere, Proposition \ref{prop:energy} implies that $|\nabla\omega|\equiv 0$. This classical result has been obtained by Dodziuk \cite{Dod81}, using the same Bochner technique approach. Since $M$ has infinite volume \cite{Yau76}, it follows that $\omega\equiv 0$. Combining with Proposition \ref{prop:isom_Ic_star}, we obtain $H_1(M;\R)\cong V_\infty$ for any complete manifold with $\Ric\ge 0$.
\end{rem}

We can view \eqref{eq:energy1} a quantitative control
of the covariant derivative by the mass of $\omega$ on the ball
where negative Ricci curvature is allowed.

Our next goal is obtaining a uniform pointwise estimate 
\begin{equation}\label{eq:uniform_pointwise}
|\omega(x)|^2\le C(n,\kappa) \fint_{B_1(p)} |\omega|^2
\end{equation}
for all $x\in B_1(p)$, where $\omega\in\Htwo(M)$; see Proposition \ref{prop:pointwise_estimate}.

The proof of \eqref{eq:uniform_pointwise} depends on a mean value theorem and Kato's inequality, which we record below.

\begin{prop}\label{prop:mean_value_subharmonic}\cite[Corollary 14.8]{Li12}
  Let $M$ be a complete $n$-manifold with $\Ric\ge -(n-1)\kappa$, where $\kappa\ge 0$. If a nonnegative smooth function $u$ on $B_1(x)$ satisfies $\Delta u\ge -bu$, where $b>0$, then
  $$u(x)\le C(n,\kappa,b) \fint_{B_1(x)} u.$$
\end{prop}

\begin{lem}[Kato's inequality]\label{lem:kato_ineq}
   Let $\omega$ be a smooth $1$-form on $M$, its norm $|\omega|$ has a weak differential satisfying
   $$|d|\omega||\le |\nabla \omega| \quad \text{almost everywhere}.$$
\end{lem}

\begin{proof}
  We include a proof for readers' convenience. For $\epsilon>0$, we set $u_\epsilon=(|\omega|^2+\epsilon^2)^{1/2}$. For every tangent vector $V$,
  $$|du_\epsilon(V)|=\dfrac{|\langle \nabla_V \omega,\omega \rangle|}{u_\epsilon}\le \dfrac{|\omega|\cdot|\nabla_V \omega|}{|\omega|}=|\nabla_V \omega|.$$
  Hence $|du_\epsilon|\le |\nabla \omega|$. As $\epsilon\to 0$, $du_\epsilon$ converges pointwise to the $1$-form $\sigma$ defined by
  $$\sigma_x(V)=\begin{cases}
     \dfrac{|\langle \nabla_V \omega,\omega \rangle_x|}{|\omega(x)|}, \quad & \text{ if } |\omega(x)|\not= 0,\\
     0, & \text{ if } |\omega(x)|= 0.
  \end{cases}$$
  Then $|\sigma|\le |\nabla \omega|$.

  It remains to show that $\sigma$ is the weak differential of $|\omega|$. For any smooth $1$-form of compact support $\eta$, we have
  $$\int_M \langle du_\epsilon,\eta \rangle = \int_M u_\epsilon d^* \eta.$$
  The left hand side is bounded by the integrand of $|\nabla \omega||\eta|$ over $M$, so dominated convergence theorem applies. On the right hand side, $u_\epsilon$ converges uniformly to $|\omega|$ and $d^* \eta$ has compact support. Hence
  $$\int_M\langle \sigma,\eta \rangle = \int_M |\omega| d^* \eta,$$
  which confirms that $\sigma$ is the weak differential of $|\omega|$.
\end{proof}

We use Proposition \ref{prop:energy} to prove a relative $L^2$-estimate for $\omega$.

\begin{lem}\label{lem:L2_estimate_balls}
   Let $M$ be a complete manifold with \eqref{eq:cond} and let $\omega \in \mathcal{H}_2^1(M)$. Then
   $$\int_{B_2(p)} |\omega|^2 \le C_1(n,\kappa) \int_{B_1(p)} |\omega|^2.$$
\end{lem}

\begin{proof}
   We write $u=|\omega|$ for convenience. Denote $\bar{u}$ the mean of $u$ on $B_2(p)$. Then
   \begin{align*}
      \int_{B_2(p)} u^2 &= \int_{B_2(p)} |u-\bar{u}|^2 + \int_{B_2(p)} \bar{u}^2\\
      &\le \int_{B_2(p)} |u-\bar{u}|^2 + C(n,\kappa)  \vol B_1(p)\cdot \bar{u}^2 \\
      &= \int_{B_2(p)} |u-\bar{u}|^2 + C(n,\kappa) \int_{B_1(p)} \bar{u}^2 \\
      &\le \int_{B_2(p)} |u-\bar{u}|^2+ C(n,\kappa) \int_{B_1(p)} (2u^2 + 2|u-\bar{u}|^2) \\
      &\le C'(n,\kappa) \int_{B_1(p)} u^2 + C''(n,\kappa) \int_{B_4(p)} |\nabla u|^2,
   \end{align*}
   where we used Poincare inequality in the last line. By Lemma \ref{lem:kato_ineq} and Proposition \ref{prop:energy},
   $$\int_{B_4(p)} |\nabla |\omega||^2 \le \int_{B_4(p)} |\nabla \omega|^2 \le (n-1)\kappa \int_{B_1(p)} |\omega|^2.$$
   The desired estimate follows.
\end{proof}

Next, we use the relative $L^2$-estimate to prove the uniform pointwise estimate \eqref{eq:uniform_pointwise}.

\begin{prop}\label{prop:pointwise_estimate}
   Let $M$ be a complete manifold with \eqref{eq:cond} and let $\omega \in \mathcal{H}_2^1(M)$. Then
   $$|\omega(x)|^2 \le C_2(n,\kappa) \fint_{B_1(p)} |\omega|^2$$
   for all $x\in B_1(p)$.
\end{prop}

\begin{proof}
   Using Bochner formula for harmonic $1$-forms \eqref{eq:Bochner}, we have
   $$\dfrac{1}{2}\Delta |\omega|^2 = |\nabla \omega|^2 + \Ric(\omega^{\#},\omega^{\#})\ge -(n-1)\kappa|\omega|^2.$$
   By relative volume comparison, Proposition \ref{prop:mean_value_subharmonic} (with $b=2(n-1)\kappa$), and Lemma \ref{lem:L2_estimate_balls},
   \begin{align*}
   |\omega(x)|^2 &\le \dfrac{C(n,\kappa)}{\vol B_1(x)} \int_{B_1(x)} |\omega|^2 \le \dfrac{C(n,\kappa)}{\vol B_1(x)} \int_{B_2(p)} |\omega|^2\\
   &\le C'(n,\kappa) \fint_{B_2(p)} |\omega|^2 \le C''(n,\kappa) \fint_{B_1(p)} |\omega|^2.
   \end{align*}
\end{proof}

Lastly, to obtain the dimension estimate from Proposition \ref{prop:pointwise_estimate}, we use a method of Peter Li; see \cite[Lemma 11]{Li80} and \cite[proof of Lemma 1]{Li97}.

\begin{proof}[Proof of Proposition \ref{prop:harmonic_bound}]
   Let $S$ be any finite dimensional subspace of $\mathcal{H}_2^1(M)$. We pick an orthonormal basis $\{\sigma_1,...,\sigma_m\}$ of $S$, where $m=\dim S$, with respect to the inner product (thanks to (\ref{eq:energy1}))
   $$\langle \omega,\omega' \rangle_B=\fint_{B_1(p)} \langle \omega(x),\omega'(x) \rangle.$$ 
   Fix any $x\in B_1(p)$. We consider the evaluation map at $x$:
   $$\mathcal{E}_x: S \to T^*_x M,\quad \omega\mapsto \omega(x).$$
   We choose an orthonormal basis $\{\tau_1,...,\tau_l\}$ of $\ker \mathcal{E}_x$, where $m-l\le n$, and then we extend it to an orthonormal basis $\{\tau_1,...,\tau_m\}$ of $S$. We write $\tau_j=\sum_i a^i_j \sigma_i$, where $(a^i_j)$ is an orthogonal matrix. Then
   $$\sum_{j=1}^m |\tau_j(x)|^2 =\sum_{i,j,k} a_j^i a_j^k \langle \sigma_i(x),\sigma_k(x) \rangle = \sum_{i,j,k} \delta^{i,k} \langle \sigma_i(x),\sigma_k(x) \rangle = \sum_{i=1}^m |\sigma_i(x)|^2.$$
   For $j=1,...,l$, we have $|\tau_j(x)|=0$ by construction. For $j=l+1,...,m$, Proposition \ref{prop:pointwise_estimate} gives 
   $$|\tau_j(x)|\le C_2(n,\kappa) \fint_{B_1(p)} |\tau_j|^2 = C_2(n,\kappa).$$
   It follows that
   $$\sum_{i=1}^m |\sigma_i(x)|^2 \le (k-l)\cdot C_2(n,\kappa) = nC_2(n,\kappa).$$
   Lastly, we integrate over $B_1(p)$ and obtain
   $$m=\fint_{B_1(p)} \sum_{i=1}^m  |\sigma_i(x)|^2 \le nC_2(n,\kappa).$$
   Since $\dim S=m\le nC_2(n,\kappa)$ holds for any finite dimensional subspace in $\Htwo(M)$, this proves a desired bound on the dimension of $\Htwo(M)$.
\end{proof}

\begin{rem}
    We note that there have been many finiteness results for spaces of harmonic 1-forms, cf. \cite{Ves67}[Theorem 2.5], Donnelly \cite[Theorem 3.3]{Don86}, and Li--Wang \cite[Theorem 4.3]{LW01}. Under
\eqref{eq:cond}, Proposition \ref{prop:harmonic_bound} below gives a bound for the dimension of the space of $L^2$ harmonic $1$-forms depending only on $n$ and $\kappa$.
\end{rem}

\section{Bounding the homology at infinity}

We prove Proposition \ref{prop:infty_bound} in this section. The proof of Proposition \ref{prop:infty_bound} depends on two ingredients. The first one is the a result of Kapovitch--Wilking that bounds the number of generators of local fundamental group.
\begin{thm}\cite{KW11}\label{thm:gen_bound}
   Let $M$ be a complete manifold. Suppose that $M$ satisfies $\Ric\ge 0$ on a metric ball $B_{R}(q)$, then the subgroup 
   $$\im (\pi_1((B_{R/4}(q),q)\to \pi_1(M,q)))$$
   can be generated by at most $C(n)$ many elements. 
\end{thm}
We will later apply Theorem \ref{thm:gen_bound} to a remote ball $B_R(q)$ that is away from $B_1(p)$ in the setting of \eqref{eq:cond}. The second ingredient is a ball covering result by Liu in the setting of \eqref{eq:cond}. 
\begin{thm}\cite{Liu93}\label{thm:ball_covering}
   Let $(M,p)$ be a complete $n$-manifold with \eqref{eq:cond}. Then for any $\eta>0$, there is a constant $N=N(n,\kappa,\eta)$ such that for each $s>0$ and each subset $S\subseteq B_s(p)$, we can cover $S$ by at most $N$ many balls with radius $\eta s$ and centers in $S$.
\end{thm}
We will apply Theorem \ref{thm:ball_covering} to $S$ as an annulus $A_r^{2r}(p):=B_{2r}(p)-\overline{B_r}(p)$, where $r$ is large.

\begin{lem}\label{lem:dim_by_covering}
   Let $U_1,...,U_N$ be path-connected open subsets in a manifold $M$ and let $U=\cup_{i} U_i$. Suppose that there is a constant $c$ such that the following hold.\\
   (1) For each $i$, it holds that
   $$\dim \im (H_1(U_i;\R)\to H_1(M;\R))\le c.$$
   (2) For each $i,j$ such that $U_i\cap U_j\not=\emptyset$, there is a path-connected open set $W_{ij}$ in $M$ such that $U_i\cup U_i \subseteq W_{i,j}$ and 
   $$\dim \im (H_1(W_{ij};\R)\to H_1(M;\R))\le c.$$
   Then 
   $$\dim \im (H_1(U;\R)\to H_1(M;\R))\le C(N,c).$$
\end{lem}

\begin{proof}
   We construct a graph $G$ from $\{U_i\}_{i=1}^N$. Each vertex $v_i$ of $G$ corresponds to $U_i$. For each pair $i,j$ such that $U_i\cap U_j\not=\emptyset$, we join an edge $e_{ij}$ between $v_i$ and $v_j$. It is clear that $G$ at most $\binom{N}{2}$ many edges. For convenience. we denote
   $$\mathcal{V}=\sum_i \im (H_1(U_i;\R)\to H_1(M;\R)),\quad \mathcal{E}=\sum_{e_{ij}} \im (H_1(W_{ij};\R)\to H_1(M;\R)).$$
   Then, by assumptions,
   $$\dim \mathcal{V}\le Nc,\quad \dim \mathcal{E}\le \binom{N}{2}c.$$

   Next, we define a continuous map $f:G\to M$ as follows. For each $i$, we choose a point $p_i\in U_i$; for each edge $e_{ij}$, we choose a point $q_{ij}\in U_i\cap U_j$. By assigning each vertex $v_i$ to $p_i$, and each edge $e_{ij}$ to a path from $p_i$ to $p_j$ in $W_{ij}$ through $e_{ij}$, we obtain a continuous map $f:G\to M$. We denote
   $$\mathcal{G}=\im (H_1(G;\R)\overset{f}\to H_1(M;\R)).$$
   Note that $G$, as a CW-complex, has at most $\binom{N}{2}$ many $1$-cells. Hence
   $$\dim \mathcal{G}\le \binom{N}{2}.$$

   To prove the desired estimate, we show that 
   \begin{equation}\label{eq:homologous_graph}
   \im (H_1(U;\R)\to H_1(M;\R)) \subseteq \mathcal{V}+\mathcal{E}+\mathcal{G}. 
   \end{equation}
   For any loop $\sigma$ in $U$, we divide it into arcs such that each arc is contained in some $U_i$. Within $U_i$, we replace the arc by a path through $p_i$ with the same endpoints; their difference is an element in $H_1(U_i;\R)$. This results in a new loop $\sigma'$. Next, for each arc of $\sigma'$ between two adjacent $p_i$ and $p_j$, we replace it by the edge $f(e_{ij})$; their difference is an element in $H_1(W_{ij};\R)$. The resulting loop, by construction, is contained in $f(G)$. This verifies \eqref{eq:homologous_graph}. It follows that
   $$\dim \im (H_1(U;\R)\to H_1(M;\R)) \le Nc+ \binom{N}{2}(c + 1).$$
\end{proof}

Liu's covering result (Theorem \ref{thm:ball_covering}) covers a remote annulus by a bounded number of balls. Combining with Theorem \ref{thm:gen_bound} and Lemma \ref{lem:dim_by_covering}, we can bound the first homology image of such annulus.

\begin{prop}\label{prop:annulus_bound}
   Under \eqref{eq:cond}, there is a constant $C_\infty(n,\kappa)$ such that for all $r\ge 10$, 
   $$\dim \im (H_1(A_r^{2r}(p);\R)\to H_1(M;\R))\le C_\infty(n,\kappa).$$
\end{prop}

\begin{proof}
   We set $\eta=1/100$. By Theorem \ref{thm:ball_covering}, the annulus $A_r^{2r}(p)$ can be covered by at most $N=N(n,\kappa)$ many balls with radius $\eta\cdot 2r = r/50$ and centered in $A_r^{2r}(p)$. For convenience, we label the centers of these balls by $q_i\in A_r^{2r}(p)$. If $B_{r/50}(q_i)$ and $B_{r/50}(q_j)$ intersect, then their union is contained in $B_{3r/50}(q_i)$, which is outside $B_{1}(p)$ as well. When $r\ge 10$, by Theorem \ref{thm:gen_bound}, 
   $$\dim \im(H_1(B_s(q_i);\R)\to H_1(M;\R))\le C(n),$$
   where $s=r/50$ or $3r/50$. Now we apply Lemma \ref{lem:dim_by_covering} and obtain the desired estimate.
\end{proof}

We are in a position to prove Proposition \ref{prop:infty_bound}.

\begin{proof}[Proof of Proposition \ref{prop:infty_bound}]
    Let $\{\sigma_1,...,\sigma_l\}$ be any finite collection of linearly independent elements in $V_\infty$. Each $\sigma_i$ can be represented by a $1$-cycle $c_i$. We choose $r$ large such that $c_i$ is contained in $B_r(p)$ for all $i$. Because $V_\infty=\cap_{j=1}^\infty V_j$, we can also represent each class $\sigma_i$ by a $1$-cycle $d_i$ that is outside $\overline{B_{2r}(p)}$. We claim that $\sigma_i$ can be represented by a $1$-cycle in $A_r^{2r}(p)$. In fact, we set 
    $$U=B_{2r}(p),\quad U'=M-\overline{B_r}(p),$$
    and apply Mayer--Vietoris sequence to the covering $\{U,U'\}$ of $M$:
    $$\dots \to H_1(U\cap U';\R)\to H_1(U;\R)\oplus H_1(U';\R)\to H_1(M;\R)\to \dots$$
    Then the exactness in the middle term shows that both $c_i$ and $d_i$ are homologous to a $1$-cycle in $U\cap U'=A_r^{2r}(p)$. Then Proposition \ref{prop:annulus_bound} implies $l\le C_\infty(n,\kappa)$.
\end{proof}

\bibliographystyle{amsalpha}
\bibliography{refs}

\begin{bibdiv}
\begin{biblist}

\bib{And90}{article}{
      author={Anderson, Michael~T.},
       title={On the topology of complete manifolds of nonnegative {R}icci curvature},
        date={1990},
        ISSN={0040-9383},
     journal={Topology},
      volume={29},
      number={1},
       pages={41\ndash 55},
         url={https://doi.org/10.1016/0040-9383(90)90024-E},
      review={\MR{1046624}},
}

\bib{Boc46}{article}{
      author={Bochner, S.},
       title={Vector fields and {R}icci curvature},
        date={1946},
        ISSN={0002-9904},
     journal={Bull. Amer. Math. Soc.},
      volume={52},
       pages={776\ndash 797},
         url={https://doi.org/10.1090/S0002-9904-1946-08647-4},
      review={\MR{18022}},
}

\bib{Car07}{misc}{
      author={Carron, Gilles},
       title={{$L^2$} harmonics forms on non compact manifolds},
         how={\href{https://arxiv.org/abs/0704.3194}{arXiv:0704.3194} [math.DG]},
        date={2007},
        note={CIMPA lecture notes},
}

\bib{CC97}{article}{
      author={Cheeger, Jeff},
      author={Colding, Tobias~H.},
       title={On the structure of spaces with {R}icci curvature bounded below. {I}},
        date={1997},
        ISSN={0022-040X,1945-743X},
     journal={J. Differential Geom.},
      volume={46},
      number={3},
       pages={406\ndash 480},
         url={http://projecteuclid.org/euclid.jdg/1214459974},
      review={\MR{1484888}},
}

\bib{CG71}{article}{
      author={Cheeger, Jeff},
      author={Gromoll, Detlef},
       title={The splitting theorem for manifolds of nonnegative {R}icci curvature},
        date={1971/72},
        ISSN={0022-040X,1945-743X},
     journal={J. Differential Geometry},
      volume={6},
       pages={119\ndash 128},
         url={http://projecteuclid.org/euclid.jdg/1214430220},
      review={\MR{303460}},
}

\bib{CMS26}{article}{
      author={Cucinotta, Alessandro},
      author={Magnabosco, Mattia},
      author={Semola, Daniele},
       title={New topological restrictions for spaces with nonnegative {R}icci curvature},
        date={2026},
     journal={arXiv:2601.14231},
}

\bib{Col97}{article}{
      author={Colding, Tobias~H.},
       title={Ricci curvature and volume convergence},
        date={1997},
        ISSN={0003-486X,1939-8980},
     journal={Ann. of Math. (2)},
      volume={145},
      number={3},
       pages={477\ndash 501},
         url={https://doi.org/10.2307/2951841},
      review={\MR{1454700}},
}

\bib{CS07}{article}{
      author={Chen, Jui-Tang~Ray},
      author={Sung, Chiung-Jue~Anna},
       title={Dimension estimate of harmonic forms on complete manifolds},
        date={2007},
        ISSN={0030-8730,1945-5844},
     journal={Pacific J. Math.},
      volume={232},
      number={1},
       pages={91\ndash 109},
         url={https://doi.org/10.2140/pjm.2007.232.91},
      review={\MR{2358033}},
}

\bib{Dod81}{article}{
      author={Dodziuk, Jozef},
       title={Vanishing theorems for square-integrable harmonic forms},
        date={1981},
        ISSN={0253-4142,0973-7685},
     journal={Proc. Indian Acad. Sci. Math. Sci.},
      volume={90},
      number={1},
       pages={21\ndash 27},
         url={https://doi.org/10.1007/BF02867014},
      review={\MR{653943}},
}

\bib{Don86}{article}{
      author={Donnelly, Harold},
       title={Bounded harmonic functions and positive {R}icci curvature},
        date={1986},
        ISSN={0025-5874,1432-1823},
     journal={Math. Z.},
      volume={191},
      number={4},
       pages={559\ndash 565},
         url={https://doi.org/10.1007/BF01162345},
      review={\MR{832813}},
}

\bib{Gal83}{misc}{
      author={Gallot, Sylvestre},
       title={A sobolev inequality and some geometric applications},
    language={English},
         how={Spectra of Riemannian manifolds, {Kaigai},{Tokyo}, 45-55.},
        date={1983},
}

\bib{Gro81}{book}{
      author={Gromov, Mikhael},
       title={Structures m\'etriques pour les vari\'et\'es riemanniennes},
      series={Textes Math\'ematiques [Mathematical Texts]},
   publisher={CEDIC, Paris},
        date={1981},
      volume={1},
        ISBN={2-7124-0714-8},
      review={\MR{682063}},
}

\bib{GSC05}{article}{
      author={Grigor'yan, Alexander},
      author={Saloff-Coste, Laurent},
       title={Stability results for {H}arnack inequalities},
        date={2005},
        ISSN={0373-0956,1777-5310},
     journal={Ann. Inst. Fourier (Grenoble)},
      volume={55},
      number={3},
       pages={825\ndash 890},
         url={https://doi.org/10.5802/aif.2116},
      review={\MR{2149405}},
}

\bib{Hol99}{article}{
      author={Holopainen, Ilkka},
       title={Volume growth, {G}reen's functions, and parabolicity of ends},
        date={1999},
        ISSN={0012-7094,1547-7398},
     journal={Duke Math. J.},
      volume={97},
      number={2},
       pages={319\ndash 346},
         url={https://doi.org/10.1215/S0012-7094-99-09714-4},
      review={\MR{1682233}},
}

\bib{KW11}{article}{
      author={Kapovitch, Vitali},
      author={Wilking, Burkhard},
       title={Structure of fundamental groups of manifolds with {Ricci} curvature bounded below},
        date={2011},
     journal={arXiv:1105.5955v2},
}

\bib{Lee01}{article}{
      author={Lee, Yong~Hah},
       title={Solutions of a certain nonlinear elliptic equation on {R}iemannian manifolds},
        date={2001},
        ISSN={0027-7630,2152-6842},
     journal={Nagoya Math. J.},
      volume={162},
       pages={149\ndash 167},
         url={https://doi.org/10.1017/S0027763000007844},
      review={\MR{1836137}},
}

\bib{Lee04}{article}{
      author={Lee, Yong~Hah},
       title={Polynomial growth harmonic functions on complete {R}iemannian manifolds},
        date={2004},
        ISSN={0213-2230},
     journal={Rev. Mat. Iberoamericana},
      volume={20},
      number={2},
       pages={315\ndash 332},
         url={https://doi.org/10.4171/RMI/391},
      review={\MR{2073122}},
}

\bib{Li12}{book}{
      author={Li, Peter},
       title={Geometric analysis},
      series={Cambridge Studies in Advanced Mathematics},
   publisher={Cambridge University Press, Cambridge},
        date={2012},
      volume={134},
        ISBN={978-1-107-02064-1},
         url={https://doi.org/10.1017/CBO9781139105798},
      review={\MR{2962229}},
}

\bib{Li80}{article}{
      author={Li, Peter},
       title={On the {S}obolev constant and the {$p$}-spectrum of a compact {R}iemannian manifold},
        date={1980},
        ISSN={0012-9593},
     journal={Ann. Sci. \'Ecole Norm. Sup. (4)},
      volume={13},
      number={4},
       pages={451\ndash 468},
         url={http://www.numdam.org/item?id=ASENS_1980_4_13_4_451_0},
      review={\MR{608289}},
}

\bib{Li97}{article}{
      author={Li, Peter},
       title={Harmonic sections of polynomial growth},
        date={1997},
        ISSN={1073-2780},
     journal={Math. Res. Lett.},
      volume={4},
      number={1},
       pages={35\ndash 44},
         url={https://doi.org/10.4310/MRL.1997.v4.n1.a4},
      review={\MR{1432808}},
}

\bib{Liu93}{incollection}{
      author={Liu, Zhong-dong},
       title={Ball covering property and nonnegative {R}icci curvature outside a compact set},
        date={1993},
   booktitle={Differential geometry: {R}iemannian geometry ({L}os {A}ngeles, {CA}, 1990)},
      series={Proc. Sympos. Pure Math.},
      volume={54, Part 3},
   publisher={Amer. Math. Soc., Providence, RI},
       pages={459\ndash 464},
         url={https://doi.org/10.1090/pspum/054.3/1216638},
      review={\MR{1216638}},
}

\bib{LT95}{article}{
      author={Li, Peter},
      author={Tam, Luen-Fai},
       title={Green's functions, harmonic functions, and volume comparison},
        date={1995},
        ISSN={0022-040X,1945-743X},
     journal={J. Differential Geom.},
      volume={41},
      number={2},
       pages={277\ndash 318},
         url={http://projecteuclid.org/euclid.jdg/1214456219},
      review={\MR{1331970}},
}

\bib{LW01}{article}{
      author={Li, Peter},
      author={Wang, Jiaping},
       title={Complete manifolds with positive spectrum},
        date={2001},
        ISSN={0022-040X,1945-743X},
     journal={J. Differential Geom.},
      volume={58},
      number={3},
       pages={501\ndash 534},
         url={http://projecteuclid.org/euclid.jdg/1090348357},
      review={\MR{1906784}},
}

\bib{Tam98}{article}{
      author={Tam, Luen-Fai},
       title={A note on harmonic forms on complete manifolds},
        date={1998},
        ISSN={0002-9939,1088-6826},
     journal={Proc. Amer. Math. Soc.},
      volume={126},
      number={10},
       pages={3097\ndash 3108},
         url={https://doi.org/10.1090/S0002-9939-98-04474-8},
      review={\MR{1459152}},
}

\bib{Ves67}{book}{
      author={Vesentini, E.},
       title={Lectures on {L}evi convexity of complex manifolds and cohomology vanishing theorems},
      series={Tata Institute of Fundamental Research Lectures on Mathematics},
   publisher={Tata Institute of Fundamental Research, Bombay},
        date={1967},
      volume={No. 39},
        note={Notes by M. S. Raghunathan},
      review={\MR{232016}},
}

\bib{Wan95}{article}{
      author={Wang, Jiaping},
       title={Linear growth harmonic functions on complete manifolds},
        date={1995},
        ISSN={1019-8385,1944-9992},
     journal={Comm. Anal. Geom.},
      volume={3},
      number={3-4},
       pages={683\ndash 698},
         url={https://doi.org/10.4310/CAG.1995.v3.n4.a5},
      review={\MR{1371213}},
}

\bib{Yau76}{article}{
      author={Yau, Shing~Tung},
       title={Some function-theoretic properties of complete {R}iemannian manifold and their applications to geometry},
        date={1976},
        ISSN={0022-2518,1943-5258},
     journal={Indiana Univ. Math. J.},
      volume={25},
      number={7},
       pages={659\ndash 670},
         url={https://doi.org/10.1512/iumj.1976.25.25051},
      review={\MR{417452}},
}

\bib{Ye24}{article}{
      author={Ye, Zhu},
       title={Maximal first {B}etti number rigidity for open manifolds of nonnegative {R}icci curvature},
        date={2024},
        ISSN={1050-6926,1559-002X},
     journal={J. Geom. Anal.},
      volume={34},
      number={4},
       pages={Paper No. 101, 12},
         url={https://doi.org/10.1007/s12220-024-01551-7},
      review={\MR{4707365}},
}

\end{biblist}
\end{bibdiv}

\end{document}